\documentclass[preprint,11pt]{elsarticle}
\usepackage[T1]{fontenc}
\usepackage{lmodern}
\usepackage[a4paper,margin=1in]{geometry}
\usepackage{booktabs,array,amsmath,amssymb,amsthm,xurl}
\usepackage{flafter}
\usepackage[section]{placeins}
\usepackage[hidelinks]{hyperref}
\biboptions{numbers,sort&compress}

\theoremstyle{plain}
\newtheorem{theorem}{Theorem}
\newtheorem{proposition}{Proposition}

\newcommand{\norm}[1]{\left\lVert #1\right\rVert}
\newtheorem{corollary}{Corollary}
\newcommand{\doi}[1]{\href{https://doi.org/#1}{\nolinkurl{#1}}}
\newcommand{\DOIprefix}{doi:\,}

\providecommand{\bibinfo}[2]{#2}
\journal{Journal of Complexity}
\hypersetup{pdftitle={Sampling complexity of diffusion coefficient recovery with variable load contrast},pdfauthor={Abhyuday Vaish and Saurabh Chandra Maury}}
\begin{document}
\begin{frontmatter}
\title{Sampling complexity of diffusion coefficient recovery \mbox{with variable load contrast}}
\author[aff1]{Abhyuday Vaish}
\ead{abhyuday.vaish2024@vitstudent.ac.in}
\author[aff2]{Saurabh Chandra Maury\corref{cor1}}
\ead{saurabhchandra.maury@vit.ac.in}
\cortext[cor1]{Corresponding author.}
\affiliation[aff1]{organization={School of Computer Science and Engineering, Vellore Institute of Technology},
 addressline={Vandalur--Kelambakkam Road},city={Chennai},postcode={600127},
 state={Tamil Nadu},country={India}}
\affiliation[aff2]{organization={Department of Mathematics, School of Advanced Sciences, Vellore Institute of Technology},
 addressline={Vandalur--Kelambakkam Road},city={Chennai},postcode={600127},
 state={Tamil Nadu},country={India}}
\begin{abstract}
How much must a second source differ from the first to improve diffusion
coefficient recovery? We study a one-dimensional Dirichlet problem with
a positive reciprocal coefficient of bounded variation. Each of $N$
queries chooses a point and a source $1+t(2x-1)$ with $0\le t\le\alpha$.
Each state reading has absolute error at most $\varepsilon$.
We prove that the optimal worst-case expected $L^2$ error is of order
$(N+1)^{-1/2}+\min\{\varepsilon^{1/4},(\varepsilon/\alpha)^{1/2}\}$
for positive contrast. The noise term is $\varepsilon^{1/4}$ at
zero contrast. The constants are uniform
in $\alpha$. The lower bound allows randomized sequential choices of
both location and source. A fixed design attains this order even without
the noise level, by searching over at most two flux constants and solving
linear programs. In 576 synthetic fits, this search gave lower mean
error than a direct rule supplied with the noise bound in 23 of 24
noisy settings. The direct rule had lower mean error in all nine
noiseless settings with distinct loads.
\end{abstract}
\end{frontmatter}

\section{Introduction}
A pressure experiment has a limited number of readings. One can move
the sensors, change the forcing, or use early readings to decide where
to measure next. If the forcing can change only slightly, a second
pressure profile may carry little additional information. We ask how
the available change in forcing and the measurement accuracy together
limit recovery of a spatially varying diffusion coefficient.

Two effects are easy to confuse. A jump can lie inside a gap between
sensors. A change in the coefficient can also have little effect on
pressure near a stationary point, even with dense measurements.
The first effect concerns where we measure. The second concerns which
source we apply. A theory for fixed and well-separated sources can
miss the second effect when a model constant grows as the sources
approach one another.

Bonito et al.~\cite{bonito} studied recovery from a full elliptic state.
Their moving-jump example relates loss of stability to a small state
gradient. Bachmayr and Nguyen~\cite{bachmayr} analyzed how the source
affects identifiability and continuity, including on an interval.
Cen and Zhou~\cite{cen_two} used two internal observations to recover
diffusion and potential coefficients. Jin et al.~\cite{jin_scattered}
studied scattered measurements with random errors. Here the unknown is
one coefficient. The data consist of finitely many point values, with
a deterministic bound on each error. We allow arbitrarily close jumps.

The optimal recovery viewpoint gives a way to separate a limitation of
the data from a limitation of a particular algorithm. Binev et al.~\cite{binev} studied recovery of a PDE solution from incomplete information,
including missing boundary data. Foucart~\cite{foucart} considered
worst-case prediction of vector-valued functions from fixed point samples.
In the present problem the measured functions are states and the target
is the coefficient inside the differential operator. The distinction
between adaptive and fixed information also arises in randomized
approximation of sequences \cite{kunsch}. Our information consists of
scalar evaluations of a nonlinear map. A lower bound for one layout
alone would leave open the value of changing it during the experiment.

\medskip\noindent\textbf{Novelty and contributions.}
We derive matching lower and upper bounds that hold uniformly as the
sources approach each other. The noise term improves in order when the ratio of load contrast to
the square root of the noise bound tends to infinity. The sampling
term remains even when a
randomized algorithm chooses both the location and the forcing after
each observation. We also give a reconstruction that needs no noise
bound. Its key estimate is that averaging the reciprocal coefficient
over sensor intervals perturbs the measured states by at most a constant
times the square of the largest gap. This accuracy permits a finite
search over unknown fluxes, with the same worst-case rates.

Section~\ref{sec:method} describes the data and the unresolved changes
between sensors. Section~\ref{sec:resolution} constructs recovery rules
for the two endpoint designs. Section~\ref{sec:contrast} proves the
uniform and sequential bounds. Section~\ref{sec:blind} gives the
noise-independent algorithm. Section~\ref{sec:tests} compares the
methods and measurement designs. Section~\ref{sec:end} discusses the limits.

\section{Measurements and indistinguishable coefficients}\label{sec:method}
For steady incompressible single-phase Darcy flow in one spatial dimension,
with constant viscosity, no gravity, and constant cross-sectional area,
Darcy's law gives flux $-a u'$ and mass balance gives its derivative $f$.
Here $u$ is pressure relative to the common prescribed endpoint pressure
and $a$ is scalar mobility, proportional to permeability under constant
viscosity. This is a reduction of the pressure balance used in porous-media
models \cite{darcy}. All quantities below are nondimensional. On $\Omega=(0, 1)$, let
$0<a_{\min}\leq a(x)\leq a_{\max}<\infty$ almost everywhere. Two known loads
$f^{(1)}=1$ and $f^{(2)}=2x$ share the same coefficient:
\begin{equation}
-(a u^{(r)\prime})'=f^{(r)},\qquad
u^{(r)}(0)=u^{(r)}(1)=0.\label{eq:pde}
\end{equation}
For discontinuous $a$, the equation is understood weakly:
\begin{equation}
\int_0^1 a u^{(r)\prime}v'\,dx=\int_0^1 f^{(r)}v\,dx,
\qquad v\in H_0^1(\Omega).\label{eq:weak}
\end{equation}
The bilinear form is bounded by $a_{\max}$ and coercive with constant
$a_{\min}$ in the derivative norm on $H_0^1(\Omega)$. The loads are in
$L^2(\Omega)$, so the weak problem has a unique solution by the
Lax--Milgram theorem. For an interface without a singular source, the state and flux $au'$ are continuous across the interface, while $u'$ may jump when $a$ is discontinuous. The weak formulation does not require a spatial derivative of $a$.

Let $f_s\in L^1(0,1)$, $s=1,\ldots,L$, and define
$F_s(x)=\int_0^x f_s(t)\,dt$. For a positive coefficient, write
$\rho=1/a$. Direct integration of $-(a u_s')'=f_s$ gives
\begin{equation}
u_s(x)=\int_0^x\rho(t)(c_s-F_s(t))\,dt,\qquad
c_s=\frac{\int_0^1\rho(t)F_s(t)\,dt}{\int_0^1\rho(t)\,dt}.
\label{eq:continuum_resistance}
\end{equation}
We use $u_s$ and $u^{(s)}$ interchangeably. The constants are
determined by the two boundary conditions for each state.

\subsection{Unobserved changes in one sensor gap}
\begin{proposition}[Localized continuum ambiguity]\label{prop:momentfiber}
Let $I$ be an interval between consecutive sensors or endpoints. If a bounded
perturbation $\delta\rho$ is supported in $I$ and satisfies
\begin{equation}
\int_I\delta\rho=0,\qquad
\int_I F_s\delta\rho=0\quad(s=1,\ldots,L),
\label{eq:moment_invisible}
\end{equation}
then every $\rho+t\delta\rho$ with a positive essential lower bound has the same constants and sensor
values as $\rho$. For $f_1=1$ and $f_2=2x$, a perturbation constant on four
equal parts of $I$, proportional to $(1,-3,3,-1)$, satisfies these conditions.
\end{proposition}
\begin{proof}
The conditions leave the denominator and each numerator defining $c_s$
unchanged. A sensor prefix contains all of $I$ or none of its interior, so
its change in Eq.~\eqref{eq:continuum_resistance} is zero. For the two stated
loads, $F_1=x$ and $F_2=x^2$. Integrating a polynomial of degree at most two
over successive equal subintervals gives a quadratic sequence. Its third
finite difference, with weights $(1,-3,3,-1)$, vanishes. This gives the three required moments.
\end{proof}

\section{Sharp recovery bounds for the endpoint sources}\label{sec:resolution}
We now allow the flux constants to vary freely and ask what any estimator can
recover from a given sensor layout. We impose a common variation budget to
control the cost of adding jumps as the layout becomes denser. Write
\[
 \mathcal A=\{a=1/\rho:\ 0<\ell\le\rho\le M\ \text{a.e.},\quad
                  \operatorname{TV}(\rho)\le V\},
\]
where $\ell<M$ and $V>0$ are fixed and $\operatorname{TV}$ denotes total
variation on $(0,1)$. Let $Z$ contain the interior sensors and both endpoints,
and let $H$ be its largest consecutive gap. Define $G_k$ to sample the first
$k$ states at the interior sensors, with $f_1=1$ and $f_2=2x$. The endpoint
values are known exactly. For absolute error at most $\varepsilon$ in each
sample, define the deterministic minimax error
\begin{equation}
 \mathcal R_k(Z,\varepsilon)=\inf_T\ 
 \sup_{\substack{a\in\mathcal A\\ \norm{e}_\infty\le\varepsilon}}
 \norm{T(G_k(a)+e)-a}_{L^2(0,1)} .
 \label{eq:minimax}
\end{equation}
The infimum runs over all maps from the sample vector to $L^2(0,1)$.
This error concerns the entire class, with no fixed grid or minimum jump
spacing. The estimators below use only the nodes, sampled states,
noise bound and class bounds.

\begin{theorem}[Resolution with one and two loads]\label{thm:resolution}
For every finite layout and $0\le\varepsilon\le\varepsilon_0$,
\begin{equation}
\begin{aligned}
\mathcal R_1(Z,\varepsilon)&\asymp H^{1/2}+\varepsilon^{1/4},\\
\mathcal R_2(Z,\varepsilon)&\asymp H^{1/2}+\varepsilon^{1/2}.
\end{aligned}\label{eq:rates}
\end{equation}
Here $\asymp$ means upper and lower bounds by positive constant multiples,
with these constants and $\varepsilon_0>0$ depending only on $\ell,M,V$.
\end{theorem}
\begin{proof}
Two coefficients whose sample vectors differ by at most $2\varepsilon$
in maximum norm can give the same data at the midpoint of those vectors.
Their $L^2$ distance divided by two is therefore a lower bound.
On the stated box, distances between coefficients and between reciprocals
are comparable by $|a-\tilde a|=|\rho-\tilde\rho|/(\rho\tilde\rho)$.
Below, $C$ denotes a positive constant depending only on the class.

\emph{Lower bounds.}
Start at the constant $r=(\ell+M)/2$ in reciprocal coordinates.
Set $b=\min\{(M-\ell)/2,V/6\}$ and $\varepsilon_0=b/64$.
Add $b(1,-3,3,-1)/3$ on the four quarters of the largest gap.
Including its edges, the added variation is at most $16b/3$.
Proposition~\ref{prop:momentfiber} gives identical data for both loads,
while the reciprocal distance is $b\sqrt{5H}/3$.

The noise example uses the stationary point mechanism of Bonito et al.~\cite{bonito}.
Instead of shifting a jump, add $b$ to $r$ on an interval of length
$w\le1/2$ centered at $1/2$. The reciprocal distance is $b\sqrt w$.
Symmetry keeps $c_1=1/2$,
so integrating the change $b(1/2-x)$ on the interval gives maximum
state change $bw^2/8$ for the first load. For either load, the change
in $c_s$ is at most $bw/\ell$ by Eq.~\eqref{eq:continuum_resistance},
since $0\le F_s,c_s\le1$. The maximum state change is thus at most
$b(1+M/\ell)w$. For $0<\varepsilon\le b/64$, take
$w=4\sqrt{\varepsilon/b}$ for one load and
$w=2\varepsilon/[b(1+M/\ell)]$ for two.
The sample differences are then at most $2\varepsilon$ for every layout.
The larger of the gap and noise lower bounds controls half their sum.

\emph{Fitting slopes from noisy values.}
We estimate derivatives by a constrained form of total variation regularization for numerical differentiation \cite{chartrand}. Write
$Z=\{0=z_0<\dots<z_n=1\}$, $I_i=(z_{i-1},z_i)$ and $h_i=|I_i|$.
For each measured state separately, choose step slopes $g_i$ by solving
\begin{equation}
\begin{aligned}
 &\min_{|g_i|\le M}\ \sum_{i=1}^{n-1}|g_{i+1}-g_i|,\\
 &Y_j=\sum_{i=1}^j h_i g_i,\qquad
 Y_0=Y_n=0,\qquad |Y_j-y_j|\le\varepsilon\quad(0<j<n).
\end{aligned}\label{eq:tube}
\end{equation}
Here $y_j$ is the noisy state at $z_j$. Auxiliary variables for the absolute
differences give a linear program. We may take any minimizer and define
the estimator arbitrarily on infeasible data. In fact the interval means
of $u_s'=\rho(c_s-F_s)$ are feasible on admissible data. Their variation
is at most that of $u_s'$: evaluate the slope at one independent uniform
point of each interval, sum the absolute differences and apply Jensen's
inequality to each difference. The product rule bounds
$\operatorname{TV}(u_s')$ by $V+M$. Compactness gives a minimizer,
so the step function $g$ has variation at most $V+M$.
Writing $Y$ for the linear interpolant of the fitted values, we have
$|Y_j-u_s(z_j)|\le 2\varepsilon$ at every node.

\emph{One load.}
Set $d=\max\{H,\sqrt{\varepsilon}\}$ and let $\widehat c$ be the leftmost
node maximizing $Y_j$ for $s=1$. The actual maximum of $u_1$ is at $c_1$.
Integrating the slope between $c_1$ and $z$ gives
\[
 \ell |z-c_1|^2/2\le u_1(c_1)-u_1(z)\le M |z-c_1|^2/2.
\]
Comparison with a node within $H$ of $c_1$ bounds the loss at
$\widehat c$ by $MH^2/2+4\varepsilon$, so
$|\widehat c-c_1|\le C d$.

Starting at zero, take the first node at distance at least $d$ to the
right and repeat from that node. Each complete block $J=[a_J,b_J]$ has
length in $[d,2d]$. Write $t_J$ for its midpoint and $\Pi$ for projection
onto $[\ell,M]$. If $|\widehat c-t_J|\ge d/2$, set
\begin{equation}
 \widehat\rho_J=\Pi\left(
 \frac{Y(b_J)-Y(a_J)}{|J|(\widehat c-t_J)}\right).
 \label{eq:onefit}
\end{equation}
On skipped blocks and any shorter last piece, copy the estimate at the
nearest retained midpoint, breaking ties to the left, or use $r$ if no
block was retained. The skipped blocks lie within $3d/2$ of $\widehat c$ and the final piece has length below $d$, for a total omitted length at most $4d$.

For almost every $x$ on a retained block, subtract
$\rho(x)(\widehat c-t_J)$ from the fitted slope average. Replacing
$\rho(t)$ by $\rho(x)$ under the integral costs at most
$\operatorname{TV}_J(\rho)(|\widehat c-t_J|+C d)$,
where the variation is taken inside the block. Replacing $c_1$ by
$\widehat c$ costs at most $CMd$ and the endpoint errors cost at most
$4\varepsilon/d$. Projection cannot increase the error. Thus
\[
 |\widehat\rho_J-\rho(x)|\le
 C\left(\operatorname{TV}_J(\rho)+\frac{d}{|\widehat c-t_J|}\right).
\]
Since the block interiors are disjoint, $\sum_J |J|\operatorname{TV}_J(\rho)^2\le 2d V^2$. On retained blocks $d+|x-\widehat c|\le5|\widehat c-t_J|$.
The integral of $d^2/(d+|x-\widehat c|)^2$ is at most $2d$.
The box bounds handle the omitted region. This proves
$\|\widehat\rho-\rho\|_{L^2}^2\le C d$.

\emph{Two loads.}
Let $\mathbf u=(u_1,u_2)$ and collect the two fitted slopes in $\mathbf g$.
For each $s$, the primitive $v_s=Y_s-u_s$ vanishes at both endpoints,
has Lipschitz constant at most $2M$ and satisfies
$\|v_s\|_\infty\le 2\varepsilon+2MH$. Integration by parts against
the derivative measures of the slopes gives
\begin{equation}
 \delta^2:=\|\mathbf g-\mathbf u'\|_{L^2}^2
 =-\sum_{s=1}^2\int_0^1 v_s\,\mathrm d(Dv_s')
 \le 4(V+M)(2\varepsilon+2MH).
 \label{eq:derrest}
\end{equation}
Neither flux constant is observed. Write $p(x)=(x,x^2)$ and
$\mathbf c=(c_1,c_2)$. Estimate both constants by
\begin{equation}
 \widehat{\mathbf c}\in\arg\min_{z\in[0,1]^2}
 \int_0^1|\det(z-p(x),\mathbf g(x))|^2\,dx .
 \label{eq:detfit}
\end{equation}
This two-variable least-squares problem has a minimizer. On each interval
we may replace $p$ by its mean $\bar p_i$ without changing the minimizers:
the cross term integrates to zero and the discarded term is independent of
$z$. For midpoint $t_i$ the mean is $(t_i,t_i^2+h_i^2/12)$.

The true vector gives a residual norm at most $\sqrt{2}\delta$, since
$\mathbf u'=\rho(\mathbf c-p)$. Optimality and the same bound for the
change from $\mathbf g$ to $\mathbf u'$ give
$\|\det(\widehat{\mathbf c}-p,\mathbf u')\|_{L^2}\le2\sqrt{2}\delta$.
For $\Delta=\widehat{\mathbf c}-\mathbf c$, this determinant equals
$\rho P$, where $P=\Delta_1(c_2-x^2)-\Delta_2(c_1-x)$.
With $\bar P=\int_0^1P(x)\,dx$, direct integration yields
\[
 \|P-\bar P\|_{L^2}^2=
 \frac{(\Delta_2-\Delta_1)^2}{12}+\frac{\Delta_1^2}{180}.
\]
This positive definite form and $\rho\ge\ell$ imply $|\Delta|\le C\delta$.
Moreover,
\[
 c_2-c_1^2=\frac{\int_0^1(x-c_1)^2\rho(x)\,dx}{\int_0^1\rho(x)\,dx}
 \ge\frac{\ell}{12M},\qquad
 c_2-c_1^2\le |c_2-x^2|+2|c_1-x|.
\]
Hence $|\mathbf c-p(x)|\ge\kappa:=\ell/(12\sqrt5 M)$ everywhere.
On $I_i$, put $b_i=\widehat{\mathbf c}-\bar p_i$ and take
\begin{equation}
 \widehat\rho_i=
 \begin{cases}
 \Pi\big((\mathbf g_i\cdot b_i)/|b_i|^2\big), & |b_i|\ge\kappa/2,\\
 r,& |b_i|<\kappa/2 .
 \end{cases}\label{eq:twofit}
\end{equation}
The difference between $b_i$ and $\mathbf c-p(x)$ is at most
$|\Delta|+\sqrt5 H$. In the first case subtract $\rho(x)b_i$ from
$\mathbf g_i$ before projecting. In the second case the same difference
between vectors is at least $\kappa/2$, so the box error is bounded by
a constant times $|\Delta|+\sqrt5 H$. In either case,
\[
 |\widehat\rho_i-\rho(x)|\le C\big(
 |\mathbf g_i-\mathbf u'(x)|+|\Delta|+H\big).
\]
Integration gives $\|\widehat\rho-\rho\|_{L^2}\le C\sqrt{H+\varepsilon}$.
Taking $1/\widehat\rho$ in both constructions proves the upper bounds.
\end{proof}

For use with randomized algorithms, these direct reconstruction rules
can be taken to be Borel measurable. In the slope programs bound each
absolute-difference auxiliary by $2M$ and take the first optimal
vertex in a fixed enumeration of candidate bases. The feasible
right-hand sides and the comparisons of candidate objectives are
Borel sets. For the determinant fit one may minimize the objective
plus $j^{-1}|z|^2$ on the square and pass to the limit as $j\to\infty$.
The regularized minimizers depend continuously on the inputs by
compactness and uniqueness. Every limit point minimizes the original
objective and has minimum Euclidean norm among its minimizers,
by comparison with each such minimizer. Convexity gives uniqueness
of this limit. The remaining comparisons have fixed tie rules.

The first state has zero slope at its maximum in the sense that its
difference quotients there tend to zero. The second slope stays positive
almost everywhere in a neighborhood of this point. This separation also
holds for other choices of the second load.

\begin{corollary}[A class of second loads]\label{cor:convex}
Keep $f_1=1$ and take $f_2=F'$ with $F\in C^2[0,1]$,
$F(0)=0$, $F(1)=1$, $F'\ge0$ and $F''\ge\lambda>0$.
The two-load rate in \eqref{eq:rates} holds with constants that may
also depend on $F$.
\end{corollary}
\begin{proof}
Use $p=(x,F(x))$ and the exact interval means of $p$.
The slope bounds still hold by monotonicity and normalization.
The centered functions $x-1/2$ and $F-\int_0^1F$ have a positive definite
Gram matrix, since a nontrivial dependence would make $F$ affine.
This replaces the polynomial identity in the determinant argument.
Strong convexity, averaged with density $\rho/\int_0^1\rho$, gives
\[
 c_2-F(c_1)\ge\frac{\lambda}{2}
 \frac{\int_0^1(x-c_1)^2\rho(x)\,dx}{\int_0^1\rho(x)\,dx}
 \ge\frac{\lambda\ell}{24M}.
\]
Use $\kappa=\lambda\ell/(24M\sqrt{1+\|F'\|_\infty^2})$ in
\eqref{eq:twofit}. The preceding upper bound follows by the Lipschitz
estimate for $p$. For the gap lower bound, solve the three homogeneous
moment conditions for four constant heights on the quarters of the gap.
Normalize a nonzero solution to maximum absolute height one. Its variation
including both edges is at most eight, and its norm is at least
$\sqrt H/2$. Multiply it by $\min\{(M-\ell)/2,V/8\}$ and add it to $r$.
The noise lower bound used only $0\le F\le1$ for the second state.
\end{proof}
The load choice matters. Repeating the unit load gives the same minimax
error as a single reading per site under bounded errors. One may ignore
the copy, and an adversary may duplicate the errors.

\section{How much does a change of load help?}\label{sec:contrast}

Suppose the experimental apparatus can vary the source within
\[
 f_t(x)=1+t(2x-1),\qquad 0\le t\le\alpha\le1.
\]
Each source has integral one. Its distance from the unit source in
the supremum norm is $t$. Write $U_t$ for the resulting state. The
forward equation is linear in the source for fixed $a$, hence
$U_t=(1-t)u_1+t u_2$. We call $\alpha$ the available load contrast.
The following quantity describes the noise contribution:
\begin{equation}
 \psi(\varepsilon,\alpha)=
 \begin{cases}
 \varepsilon^{1/4},&0\le\alpha\le\sqrt{\varepsilon},\\
 (\varepsilon/\alpha)^{1/2},&\sqrt{\varepsilon}<\alpha\le1 .
 \end{cases}\label{eq:psi}
\end{equation}
Let $\mathcal R_\alpha^{\rm pair}$ denote the risk in
\eqref{eq:minimax} for the two states $U_0,U_\alpha$ at the same sites,
each reading having its own bounded error.

\begin{theorem}[Uniform dependence on contrast]\label{thm:contrast}
For every finite layout and $0\le\varepsilon\le\varepsilon_0$,
\begin{equation}
 \mathcal R_\alpha^{\rm pair}(Z,\varepsilon)
 \asymp \sqrt H+\psi(\varepsilon,\alpha).
 \label{eq:contrast}
\end{equation}
The constants are independent of $\alpha$, including at $\alpha=0$.
\end{theorem}
\begin{proof}
The moment perturbation in Proposition~\ref{prop:momentfiber}
preserves every $U_t$. For the noise bound, let $\varepsilon>0$ and use
the centered block in the proof of Theorem~\ref{thm:resolution}, now
with $w=\gamma\psi(\varepsilon,\alpha)^2$. Choose $\gamma>0$ so
$\gamma\sqrt{\varepsilon_0}\le1/2$ and
$b\gamma^2/8+b(1+M/\ell)\gamma\le2$.
For every $t\in[0,\alpha]$ the sup norm of the change in $U_t$ is at most
\[
 bw^2/8+\alpha b(1+M/\ell)w\le 2\varepsilon,
\]
since $\psi^4\le\varepsilon$ and $\alpha\psi^2\le\varepsilon$.
The reciprocal separation is $b\sqrt{\gamma}\,\psi$.
In particular the midpoint data are admissible simultaneously at
every location and for every allowed source.

For the upper bound use the unit load alone when
$\alpha\le\sqrt{\varepsilon}$. Otherwise, given readings $y_0,y_\alpha$,
form the data
\begin{equation}
 \left(y_0,\ \frac{y_\alpha-(1-\alpha)y_0}{\alpha}\right)
 \label{eq:unmix}
\end{equation}
for $(u_1,u_2)$. The second error is bounded by
$(2-\alpha)\varepsilon/\alpha$. Apply the two-load algorithm, using the
individual error bounds in the two slope fits. The larger bound controls
both terms in \eqref{eq:derrest}. If it exceeds $\varepsilon_0$,
the box bound alone gives the asserted estimate since then
$\varepsilon/\alpha>\varepsilon_0/2$.
\end{proof}

The same argument applies to $f_t=1+t(F'-1)$ under the assumptions of
Corollary~\ref{cor:convex}. Use its moment construction and two-load
estimator. The constants may depend on $F$ but remain uniform in $t$
and $\alpha$ for that fixed $F$. The transition in \eqref{eq:psi}
describes an order of error. It need not predict which reconstruction
has the smaller error on an individual field.

\subsection{Sequential measurements and randomization}
A query specifies a location $x\in(0,1)$ and a source parameter
$t\in[0,\alpha]$. It returns $U_t(x)+\eta(x,t)$ for an unknown
function $\eta$ with $\sup_{x,t}|\eta(x,t)|\le\varepsilon$.
The algorithm may use a random seed and all previous answers to
choose the next query. Its output $A$ is an $L^2$ function.
Take measurable rules and Borel error functions. Here $\|\eta\|_\infty$
denotes the pointwise supremum. For an integer $N\ge1$,
write
\[
 E_N(\varepsilon,\alpha)=
 \inf_A\ \sup_{a\in\mathcal A,\ \|\eta\|_\infty\le\varepsilon}
       \mathbb E\|A-a\|_{L^2},
\]
where the algorithm uses at most $N$ scalar queries and the expectation
is over its seed. The field and the error function are fixed before the
seed is drawn. This model permits exact repetition of a corrupted
answer. The upper bounds also allow a different bounded error on each
query.

\begin{theorem}[Sampling complexity]\label{thm:budget}
For the full range of contrasts and noise levels in
Theorem~\ref{thm:contrast},
\begin{equation}
 E_N(\varepsilon,\alpha)\asymp
 (N+1)^{-1/2}+\psi(\varepsilon,\alpha).
 \label{eq:budget}
\end{equation}
A deterministic choice of locations and loads made before observing
any data attains this order.
\end{theorem}
\begin{proof}
For $N\ge2$, use $\lfloor N/2\rfloor$ interior sites that divide
the interval into equal pieces and query $U_0$ and $U_\alpha$ there.
Their largest gap is at most
$2/(N+1)$. For $N=1$ the box midpoint in reciprocal coordinates suffices.

For the noise term take the two fields from Theorem~\ref{thm:contrast}
and define each error function to give the same midpoint response
on the entire query domain. Couple the two runs by using the same seed.
The answers and hence the outputs agree for every seed. Taking expectations
in the triangle inequality proves the noise bound.

For the sampling term, partition the domain into $2N$ equal intervals.
On interval $j$ add the four-part perturbation from
Theorem~\ref{thm:resolution} to the constant reciprocal $r$.
Denote the resulting coefficient by $a_j$ and the constant coefficient
by $a_0$. For every source, $a_j$ and $a_0$ give exactly the same
answers outside the interior of interval $j$. Their distance is at least
$D=b\sqrt{5/(2N)}/(3M^2)$.
Run the algorithm on $a_0$ without noise. If $p_j$ is the probability
of ever querying the interior of interval $j$, then
$\sum_j p_j\le N$. Fix an index $j$ with $p_j\le1/2$.
This choice uses the distribution of the algorithm, independently
of the realized seed. Couple the noiseless runs on $a_0$ and $a_j$.
On the event that the constant-field run avoids the chosen interval,
induction on the queries gives identical histories, stopping decisions
and outputs. The sum of the two expected errors is at least
$(1-p_j)D$. At least one expected error is therefore at least $D/4$.
Combining the lower bounds proves \eqref{eq:budget}.
\end{proof}

This lower bound also covers a budget imposed in expectation for each
input, provided the algorithm stops almost surely. Indeed, the sum of
the visit probabilities is bounded by the expected number of queries
on the constant input. The deterministic upper design already obeys the
stronger fixed budget.

Consequently a target error $\tau$ smaller than a sufficiently small
constant times $\psi$ is impossible regardless of the budget. When
$\tau$ exceeds a sufficiently large constant times $\psi$ and is small
compared with the class diameter, the required number of readings is
of order $\tau^{-2}$. This is a statement about information cost.
The amount of computation can differ substantially between methods.

\section{Recovery without a supplied noise level}\label{sec:blind}

The choice in \eqref{eq:unmix} uses the noise level. We now give a
single estimator that works across the transition without that input.
It fits the two measured states directly. The starting point is
constrained residual minimization, also called Ivanov regularization
\cite{ivanov}. A difficulty is that the flux constants depend on the
unknown field. Kaltenbacher and Manns \cite{manns} study relaxations
for global bounds in coefficient identification. Here direct integration
leaves at most two scalar search variables.

Take the intervals $I_i$ between adjacent nodes, with lengths $h_i$.
Let $K=2$ for $\alpha>0$ and $K=1$ at $\alpha=0$, when we use only the
first channel. Index the measured primitives by $s$ and write them as
$P_1=x$ and, if present, $P_2=(1-\alpha)x+\alpha x^2$.
In this section $y_{sj}$ denotes the reading for primitive $P_s$
at $z_j$.
For $q\in[\ell,M]^n$ with $\sum_{i<n}|q_{i+1}-q_i|\le V$ and trial
fluxes $d\in[0,1]^K$, set
\[
 L_{sj}(q,d)=\sum_{i\le j}q_i\int_{I_i}(d_s-P_s(x))\,dx,\qquad
 R(d)=\min_q\max_{s,\ 1\le j\le n}|L_{sj}(q,d)-y_{sj}|.
\]
Include $z_n=1$, $y_{sn}=0$ in this objective. For fixed $d$ this
is a linear program with a common residual variable and auxiliary
variables for the absolute jumps. The feasible set for $q$ is compact.

\begin{theorem}[A finite search independent of noise]\label{thm:blind}
Partition $[0,1]^K$ into dyadic cubes of side $s_*\le H^2$, stopping
at the first such level. Evaluate $R$ at the centers, allowing the
pruning rule below. Choose a tested flux vector with score at most
the smallest final center score and return $1/q$ from its minimizer.
For all $\varepsilon$ in Theorem~\ref{thm:contrast}, this algorithm
attains \eqref{eq:contrast} without knowing $\varepsilon$.
It suffices to solve $O(H^{-2K})$ linear programs of size $O(n)$
in variables and constraints.
\end{theorem}
\begin{proof}
Let $q^0_i$ be the mean of the true reciprocal on $I_i$. Averaging
preserves the bounds and does not increase variation by the ordered-point
argument in the slope fit. For the true flux $c_s$ of $P_s$,
the error on one complete interval in replacing $\rho$ by $q_i^0$ is
\[
 \left|\int_{I_i}(\rho-q_i^0)(P_s-\overline P_{s,i})\right|
 \le 2h_i^2\operatorname{TV}_{I_i}(\rho),
\]
where $\overline P_{s,i}$ is the cell mean. The constant term cancels
and each primitive is 2-Lipschitz. Every measured prefix is a union of
complete intervals. Thus $R(c)\le\varepsilon+2VH^2$.
For fixed $q$, changing $d$ to $d'$ moves each prediction by at most
$M\|d-d'\|_\infty$. Minimizing in both directions proves the same
Lipschitz bound for $R$. A nearest final center gives the chosen score
$R_*\le\varepsilon+(2V+M/2)H^2$.

For the returned reciprocal $q$, viewed as a step function, let $c(q)$
be its actual flux vector. The endpoint residual gives
$|d_s-c_s(q)|\int_0^1 q\le R_*$. Since $q>0$, the correction on
every shorter prefix is also at most $R_*$. The two admissible
coefficients $1/q$ and $a$ therefore differ in measured states by at
most $\delta=2R_*+\varepsilon$.

Two fields whose noiseless samples differ by at most $\delta$ have
distance at most $2\mathcal R_\alpha^{\rm pair}(Z,\delta/2)$ by the
midpoint argument, using duplicate values at zero contrast. For
$\delta/2>\varepsilon_0$ the same order bound follows from the box
since $\psi(\delta/2,\alpha)$ is bounded below by a positive
class-dependent constant. Now $\psi$ is increasing in its first
argument and $\psi(Cv,\alpha)\le\sqrt C\,\psi(v,\alpha)$ for $C\ge1$.
Using $\varepsilon+H^2\le2\max\{\varepsilon,H^2\}$ and
$\psi(H^2,\alpha)\le\sqrt H$ gives the required bound.
The last level has at most $(2/H^2)^K$ centers. Including all coarser
levels changes this only by a constant factor. Cumulative cell mass
variables allow a sparse formulation. Set $S_0=0$ and
$S_i=S_{i-1}+h_iq_i$. Introduce analogous prefix sums of
$q_i\int_{I_i}P_s$ for each channel. Each residual then involves only
two prefix sums and the fixed trial flux. The number of nonzero
constraint entries is also $O(n)$ for fixed $K$.
\end{proof}

In computation we start at the center of the full cube. A cube of side
$s$ and center $d$ can be discarded if $R(d)-Ms/2$ exceeds the best
score already seen. This test follows from the Lipschitz bound. Otherwise
we divide it into $2^K$ equal children until we reach the final level.
We keep the best center across all levels. The bound counts linear
programs, with no claim of optimal running time. The same proof for the
convex primitive in Corollary~\ref{cor:convex} replaces 2 in the
consistency estimate by $\max(1,\|F'\|_\infty)$.

\paragraph{Why the quadratic scale appears.}
The order $H^2$ cannot generally be improved for this particular
averaging step. Take a uniform grid with $H\le 1/2$, a reciprocal
$\rho=r+b$ on $(0,H/2)$ and $\rho=r$ elsewhere, with $r,b$ as in
Theorem~\ref{thm:resolution}. Let $q^0$ be its cell averages. The
total mass $S$ and first-cell mass $S_1$ agree for the two fields.
Averaging increases the first moment of the first cell by
$bH^2/8$, leaving all other cell moments unchanged. Under the unit
source the flux constant therefore increases by $bH^2/(8S)$.
The absolute state change at $H$ is
\[
 \frac{bH^2}{8}\left(1-\frac{S_1}{S}\right)
 \ge \frac{b\ell H^2}{16M}.
\]
This example concerns the averaging error alone. It does not imply a
lower bound on the number of flux trials for other algorithms.

\section{Numerical tests}\label{sec:tests}

We use absolute $L^2$ coefficient error on $(0,1)$, with
$\ell=1/4$, $M=5/4$ and $V=3$. All data are synthetic. We integrate
\eqref{eq:continuum_resistance} on each constant piece and evaluate
the squared error on the union of the true and estimated partitions.
The true jump locations are hidden from the estimators. We use the
direct procedures in \eqref{eq:tube}--\eqref{eq:twofit}. For the slope
fit we use HiGHS dual simplex with primal and dual tolerances $10^{-9}$
or the sample slopes for exact data. We compare geometric lengths
and distances in the one-load rule with a tolerance of 32 times
double-precision machine epsilon on the unit interval. For
\eqref{eq:detfit} we test the unconstrained minimizer when feasible
and minimize on each edge of the square.

We draw half of each collection of fields with one jump. For the
remaining fields the jump count is uniform on $\{2,3,4\}$. We sort
independent uniform locations in $(0,1)$ and draw independent
coefficient values uniformly on $[0.8,4]$. We redraw the locations
and levels at fixed count until each piece has length at least 0.08
and the reciprocal variation is at most 3. This sampling scheme covers
a restricted part of $\mathcal A$. The field averages below do not
estimate a worst-case error.

\subsection{Varying the load contrast}
We used 16 fields (NumPy seed 934811) on uniform grids with
$n=8,16,32$ intervals. For each field and grid we drew two vectors
of $n-1$ independent uniform numbers on $[-1,1]$, one per channel.
We reused them across the contrasts and noise levels in
Table~\ref{tab:contrast}, scaling them by $\varepsilon$.
We used only the first channel at zero contrast. Endpoints stayed exact.

The direct rule uses the unit source alone for
$\alpha\le\sqrt{\varepsilon}$ and the transformed measurements
\eqref{eq:unmix} otherwise. It knows $\varepsilon$. The residual
search uses the available raw channels and the class bounds alone.
It implements Theorem~\ref{thm:blind} in breadth-first order with
HiGHS dual simplex and the same feasibility tolerances. We add $10^{-9}$
to the best score in the pruning test to avoid discarding close ties.
We retain the first strict improvement and use the solver's returned
minimizer in case of nonuniqueness. The two methods differ in the
constraints they impose and in their use of both channels. The comparison
does not measure the benefit of withholding the noise level.

\begin{figure}[htbp]\centering
\includegraphics[width=.98\linewidth]{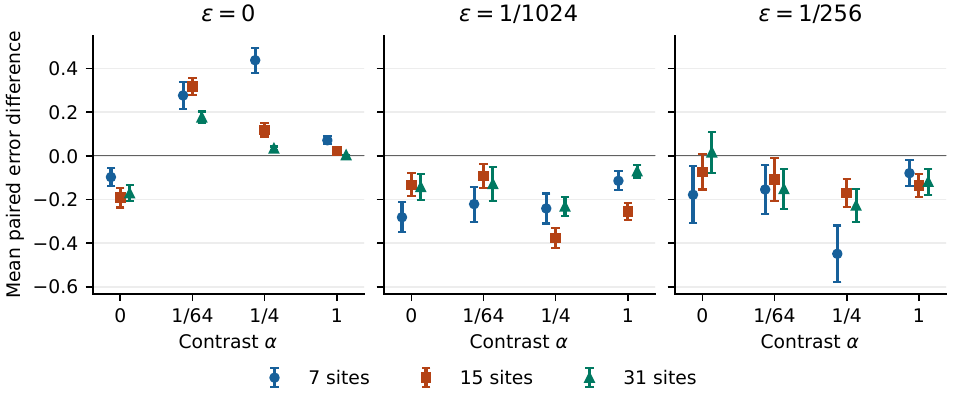}
\caption{Residual search minus direct error at the same sites.
Points show means of 16 paired differences. Bars give one sample
standard error of the paired mean. Negative values favor the search.
The horizontal positions show distinct contrast settings with offsets
for visibility. At zero contrast we use one channel.}\label{fig:contrast}
\end{figure}

\begin{table}[htbp]\centering\small
\caption{Results at 31 interior sites. Errors are means and sample
standard deviations over 16 fields. Wins count fields with smaller
search error. The last column gives the mean number of linear programs
per search.}\label{tab:contrast}
\begin{tabular}{llccrr}\toprule
$\varepsilon$ & $\alpha$ & Direct & Search & Wins & Programs\\\midrule
0 & 0 & $0.367\pm0.124$ & $0.196\pm0.114$ & 14 & 351.4\\
 & 1/64 & $0.123\pm0.117$ & $0.300\pm0.100$ & 0 & 4095.5\\
 & 1/4 & $0.123\pm0.117$ & $0.157\pm0.114$ & 1 & 4369.8\\
 & 1 & $0.123\pm0.117$ & $0.127\pm0.114$ & 3 & 6028.2\\
\midrule
1/1024 & 0 & $0.792\pm0.237$ & $0.650\pm0.196$ & 12 & 361.6\\
 & 1/64 & $0.792\pm0.237$ & $0.664\pm0.132$ & 11 & 4893.2\\
 & 1/4 & $0.828\pm0.196$ & $0.597\pm0.140$ & 15 & 5259.5\\
 & 1 & $0.614\pm0.124$ & $0.544\pm0.132$ & 10 & 7552.0\\
\midrule
1/256 & 0 & $0.943\pm0.292$ & $0.959\pm0.338$ & 9 & 375.5\\
 & 1/64 & $0.943\pm0.292$ & $0.791\pm0.203$ & 10 & 6279.8\\
 & 1/4 & $1.005\pm0.237$ & $0.779\pm0.189$ & 10 & 6848.8\\
 & 1 & $0.857\pm0.182$ & $0.738\pm0.194$ & 9 & 9709.2\\
\bottomrule\end{tabular}
\end{table}

The search gave lower mean error in 23 of 24 noisy settings
(Figure~\ref{fig:contrast}). The exception was the single channel
at 31 sites and $\varepsilon=1/256$. In that setting the search won on
nine fields but had the larger mean error. Across all noisy settings
the search won 217 of 384 field comparisons. On the 18 noisy settings
with positive contrast we also ran each branch of the direct rule
separately. The search had lower mean error than both branches in all
18 settings. For example, at 31 sites, $\alpha=1/64$ and
$\varepsilon=1/256$, always unmixing gave mean error 1.718. The
unit source alone gave 0.943 and the search gave 0.791.

With noiseless data and
$\alpha>0$, the direct method gave the smaller mean error in all nine
settings. Exact unmixing then recovers the same second state for each
positive contrast. In contrast, the flux grid has fixed precision
at a given resolution. At 31 sites the mean search error was 0.300 for
$\alpha=1/64$ and 0.127 for $\alpha=1$. These finite differences are
consistent with an order bound that does not specify leading constants.

The cost was substantial. Across 576 fits the search solved 1,315,386
linear programs, with a median of 845 and a range from 55 to 12,781
per fit. At 31 sites, full contrast and $\varepsilon=1/256$, the
search reduced mean error from 0.857 to 0.738 but required about
9,709 programs per field. At the same resolution and zero noise the
direct method computes its slopes without a linear program.

\subsection{Checks on the implementation}
We recomputed all 576 selected-center scores with a separate linear
program using explicit prefix integrals instead of cumulative mass
variables. The largest discrepancy was below $3.2\times10^{-11}$.
Two-point Gaussian quadrature on the joint partition reproduced the
actual state residuals within $1.2\times10^{-16}$. For the first field
at seven sites and noise $1/1024$, we also enumerated every final
center for contrasts zero and one (64 and 4096 centers). Both best
scores matched the pruned search within $10^{-8}$. These checks concern
objective values. A small objective need not identify a unique field.

For the lower bounds we checked the three vanishing moments in exact
rational arithmetic on every interval in partitions of size
$2N$ for $N=1,2,4,8,16,32,64$. We also checked the block bound in
Theorem~\ref{thm:contrast} with $\gamma=1/2$ for
$\varepsilon=2^{-k}$, $k=8,10,\ldots,24$, and
$\alpha\in\{0,1,2^{-1},\ldots,2^{-12}\}$. All 254 interval checks
and 126 noise--contrast checks passed. These calculations check
specific algebraic examples. The general guarantees follow from the proofs.

\subsection{Adding a load or moving the sensors}
We compare three designs. Design $A$ measures the first state at $m$
interior sites, $B$ measures it at $2m$ sites, and $C$ measures both
states at the same $m$ sites as $A$. Thus $C-A$ holds the sites fixed
and $C-B$ holds the reading count fixed. For $k$ sites we use either
$t_j=j/(k+1)$ or $t_j+0.35\sin(2\pi t_j)/(2\pi)$, $1\le j\le k$.
The latter map has derivative between 0.65 and 1.35. Design $B$ relocates
the sites. We assign no installation cost or cost to changing loads.

Here $\alpha=1$. We generated a separate collection of 48 fields
with seed 74501 using the same field distribution.
For each field and $m\in\{7,15,31\}$ we draw $2m$ independent uniforms
on $[-1,1]$. We reuse this vector across layouts and noise levels,
multiplying it by $\varepsilon\in\{0,0.00025,0.002,0.0075\}$.
Design $A$ uses the first half, $B$ uses the whole vector and $C$ uses
one half per load. The endpoints remain exact. We report field averages.
Random perturbations of this kind do not estimate the worst-case error.

For the direct method we apply the single-load estimator to $A,B$
and the two-load estimator to $C$. Since the direct procedures differ between loads, we
also apply a common solver to all designs. For 64 uniform cells with reciprocal values $r_i$ satisfying $1/4\le r_i\le5/4$, it minimizes
\[
 \sum_{s,j}(u_s(z_j;\mathbf r)-y_{sj})^2+
 10^{-6}\sum_{i=1}^{63}\sqrt{(r_{i+1}-r_i)^2+10^{-6}}.
\]
The fluxes are recomputed at each evaluation. The variation term is a
penalty and does not enforce a hard cap. We fixed this weight before the
experiment. Its influence relative to the unnormalized data term depends
on the reading count. L-BFGS-B~\cite{lbfgsb} starts at $r_i=0.75$ with
a 200-iteration budget and SciPy function and gradient tolerances
$10^{-13}$ and $10^{-9}$. A central difference with step $10^{-5}$
on the first field of each configuration agreed with the analytic
directional derivative within $1.6\times10^{-12}$.

\begin{figure}[htbp]\centering
\includegraphics[width=.94\linewidth]{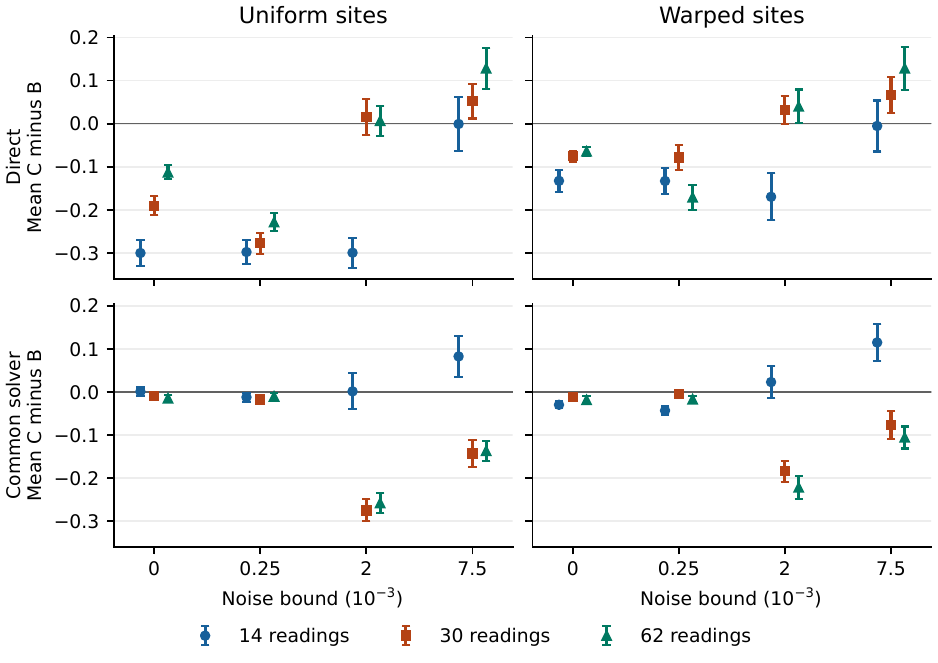}
\caption{Mean paired difference in absolute $L^2$ error at the same number
of readings. Negative values favor two loads. Bars show one standard
error across 48 fields. Positions are offset for clarity. The upper panels
compare the constructive estimators. The lower panels use a common solver
with a 200-iteration limit.}\label{fig:design}
\end{figure}

Figure~\ref{fig:design} shows why the asymptotic rates do not dictate
a unique choice. At $\varepsilon=0.002$ on uniform sites, the common
solver gave mean errors of 0.5416, 0.7018 and 0.7032 for $A,B,C$ at $m=7$.
At $m=15$ they were 0.6449, 0.8612 and 0.5867. In that second comparison
$C$ improved on $B$ for 46 of 48 fields. The direct estimators gave
0.7432 for $B$ and 0.7588 for $C$ in the same setting. Across the
24 combinations of layout, budget and noise, $C$ had smaller mean error
than $B$ in 16 cases for the direct procedures and 19 for the common
solver. The same fields recur across settings. These counts summarize
the design grid and do not represent independent trials.

All 3,456 common-solver fits enter the comparison, including 1,735
that reached the iteration cap. In a follow-up we raised the limit to 1500 iterations and
restarted every fit from the original constant. All fits reported successful
termination. Only the noiseless comparison at seven uniform sites changed
direction. There, the mean difference $C-B$ moved from $+0.0009$ to
$-0.0050$, giving 20 of 24 comparisons in favor of two loads at the
larger budget. Successful termination does not guarantee a global minimum.
The underlying records include all paired errors and termination codes.

\subsection{Computational record}
The contrast experiment used Python 3.13.5, NumPy 2.4.5, SciPy 1.15.3
and highspy 1.16.1 on an Intel Core i7-13620H. Seven workers ran
independent cases with one HiGHS thread each. The allocation experiment
used SciPy's linear programming and L-BFGS-B interfaces. In a replay
we found that floating-point comparisons could separate equal geometric
distances in the one-load procedure. Applying the tolerance specified
above changed 526 of 3,456 direct errors by more than $10^{-10}$, all
for design $B$. No mean $C-B$ comparison changed sign. Recomputing the
geometry to 70 decimal digits, with the same fitted slopes, reproduced
the corrected errors in all 2,304 one-load cases within
$4.2\times10^{-15}$.

OpenAI's ChatGPT and Codex assisted with planning and evaluating the
numerical tests. We used Codex (GPT-6, OpenAI) to write and run scripts
for the flux search, the second linear program check and the figures.
Earlier model versions were not recorded. The scripts use NumPy to
summarize the saved errors and Matplotlib to plot them.

\section{Conclusions and open questions}\label{sec:end}
The source contrast determines how much the second profile can change
the noise term. When $\alpha\le\sqrt{\varepsilon}$, even sequential
selection from the full family of sources cannot improve the one-load
order. When $\alpha$ is fixed and positive, the noise term has order
$\sqrt{\varepsilon}$ as the noise decreases. In both regimes, local
changes with vanishing moments keep the sampling error at least of
order $N^{-1/2}$. A fixed design reaches these orders.

The residual search makes the rates attainable without a prescribed
noise level at a potentially high computational cost. The finite-grid
tests also show that rate optimality allows substantial differences in
accuracy. Reducing the number of flux trials while retaining a certified
bound on the residual is an open computational question.

The results assume a known reciprocal box and variation cap, exact
endpoint values and bounded observation errors. With independent
measurement noise, repeated readings could carry information that our
error model excludes. The proofs use the one-dimensional flux identity
and a fixed family of sources. Extending the lower bounds to more
general forcing constraints and finding analogues in higher dimensions
require separate arguments.

\section*{Author contributions}
\textbf{Abhyuday Vaish} contributed to the investigation, original
draft and revisions. \textbf{Saurabh Chandra Maury} provided supervision,
guidance, review and feedback on the manuscript.

\section*{Funding}
This study received no funding.

\section*{Declaration of competing interest}
The authors declare no competing interests.

\section*{Data and code availability}
The authors will provide the synthetic fields, experiment settings,
scripts, and numerical records on reasonable request to the corresponding
author.

\section*{Declaration of generative AI and AI-assisted technologies in the manuscript preparation process}
We used OpenAI's ChatGPT and Codex to check sources, draft and revise
substantial parts of the text, and help develop and check proofs.
Section~\ref{sec:tests} describes their computational use.
The first author reviewed the text and has been checking the derivations
and results. Both authors take full responsibility for the article.


\begin{thebibliography}{99}
\bibitem{bonito}
\bibinfo{author}{A.~Bonito}, \bibinfo{author}{A.~Cohen},
  \bibinfo{author}{R.~DeVore}, \bibinfo{author}{G.~Petrova} and \bibinfo{author}{G.~Welper}, \bibinfo{title}{{Diffusion Coefficients
  Estimation for Elliptic Partial Differential Equations}},
  \emph{SIAM J. Math. Anal.}, \textbf{49}
  (\bibinfo{year}{2017}), \bibinfo{pages}{1570--1592}.
  \DOIprefix\doi{10.1137/16M1094476}.
\bibitem{bachmayr}
\bibinfo{author}{M.~Bachmayr} and \bibinfo{author}{V.K. Nguyen},
  \bibinfo{title}{{Identifiability of diffusion coefficients for source terms
  of non-uniform sign}}, \emph{Inverse Probl. Imaging}, \textbf{13} (\bibinfo{year}{2019}), \bibinfo{pages}{1007--1021}.
  \DOIprefix\doi{10.3934/ipi.2019045}.
\bibitem{cen_two}
\bibinfo{author}{S.~Cen} and \bibinfo{author}{Z.~Zhou}, \bibinfo{title}{{Numerical
  Reconstruction of Diffusion and Potential Coefficients from Two Observations:
  Decoupled Recovery and Error Estimates}}, \emph{SIAM J. Numer.
  Anal.}, \textbf{62} (\bibinfo{year}{2024}), \bibinfo{pages}{2276--2307}. \DOIprefix\doi{10.1137/23M1590743}.
\bibitem{jin_scattered}
\bibinfo{author}{B.~Jin}, \bibinfo{author}{Q.~Quan} and \bibinfo{author}{W.~Zhang}, \bibinfo{title}{{Error analysis of the inverse
  conductivity problem with scattered measurements}}, \emph{IMA J.
  Numer. Anal.}  (\bibinfo{year}{2026}), \bibinfo{pages}{drag116}.
  \DOIprefix\doi{10.1093/imanum/drag116}.
\bibitem{binev}
P. Binev, A. Bonito, A. Cohen, W. Dahmen, R. DeVore and G. Petrova, Solving PDEs with Incomplete Information, \emph{SIAM J. Numer. Anal.}, \textbf{62} (2024), 1278--1312. \DOIprefix\doi{10.1137/23M1546671}.
\bibitem{foucart}
S. Foucart, Optimal prediction of vector-valued functions from point samples, \emph{J. Complexity}, \textbf{92} (2026), 101981. \DOIprefix\doi{10.1016/j.jco.2025.101981}.
\bibitem{kunsch}
R. J. Kunsch, E. Novak and M. Wnuk, Randomized approximation of summable sequences --- adaptive and non-adaptive, \emph{J. Approx. Theory}, \textbf{304} (2024), 106056. \DOIprefix\doi{10.1016/j.jat.2024.106056}.
\bibitem{darcy}
\bibinfo{author}{S.A. Larki}, \bibinfo{author}{K.S. Sorbie},
  \bibinfo{author}{A.~Beteta}, \bibinfo{author}{A.~Skauge} and \bibinfo{author}{E.J. Mackay}, \bibinfo{title}{{Scaling theory of
  incompressible two phase flow in porous media with tensor permeabilities}},
  \emph{Comput. Geosci.}, \textbf{30}
  (\bibinfo{year}{2026}), \bibinfo{pages}{19}.
  \DOIprefix\doi{10.1007/s10596-026-10415-8}.
\bibitem{chartrand}
\bibinfo{author}{R.~Chartrand}, \bibinfo{title}{{Numerical Differentiation of
  Noisy, Nonsmooth Data}}, \emph{ISRN Appl. Math.}, \textbf{2011} (\bibinfo{year}{2011}), \bibinfo{pages}{164564}.
  \DOIprefix\doi{10.5402/2011/164564}.
\bibitem{ivanov}
C. Clason and A. Klassen, Quasi-solution of linear inverse problems in non-reflexive Banach spaces, \emph{J. Inverse Ill-Posed Probl.}, \textbf{26} (2018), 689--702. \DOIprefix\doi{10.1515/jiip-2018-0026}.
\bibitem{manns}
B. Kaltenbacher and P. Manns, Locally-averaged McCormick relaxations for discretization-regularized inverse problems, \emph{Inverse Problems}, \textbf{42} (2026), 045015. \DOIprefix\doi{10.1088/1361-6420/ae5d67}.
\bibitem{lbfgsb}
\bibinfo{author}{C.~Zhu}, \bibinfo{author}{R.H. Byrd}, \bibinfo{author}{P.~Lu} and \bibinfo{author}{J.~Nocedal}, \bibinfo{title}{{Algorithm 778: L-BFGS-B:
  Fortran Subroutines for Large-Scale Bound-Constrained Optimization}},
  \emph{ACM Trans. Math. Softw.}, \textbf{23}
  (\bibinfo{year}{1997}), \bibinfo{pages}{550--560}.
  \DOIprefix\doi{10.1145/279232.279236}.
\end{thebibliography}
\end{document}